\documentclass[a4paper,12pt]{article}
\usepackage[utf8]{inputenc} 
\usepackage[english]{babel}
\usepackage{amsfonts,amssymb}
\title{Lyapunov-Razumikhin Functions and Uniform Partial Boundedness of Solutions with Partial Control of Prehistories\footnote{This research was supported by the Russian Science Foundation (project No. 25-21-00830)}}
\author{K.S. Lapin, S.V. Lapin}
\date{}
\begin{document}
\maketitle

\hspace{11.7cm}UDC 517.925.54
\vspace{0.5cm}

\begin{abstract}
In this paper, for functional-differential equations of retarded type, in terms of Lyapunov-Razumikhin functions, a sufficient condition for uniform partial boundedness of solutions with partial control of prehistories is obtained. As corollaries, in terms of Lyapunov-Razumikhin functions, sufficient conditions for uniform partial boundedness and uniform boundedness of solutions are obtained.
\vspace{1mm}

Bibliography: 11 titles.
\vspace{1mm}


\end{abstract}
\vspace{0.5cm}

\centerline{\bf 1. Introduction}
\vspace{0.5cm}

In the works of N.N. Krasovsky \cite{Kra1} and B.S. Razumikhin \cite{Ras1} in the study of asymptotic stability of solutions of systems of differential equations with delay, respectively, the method of Lyapunov-Krasovsky functionals and the method of Lyapunov-Razumikhin functions were created, which generalize the classical method of Lyapunov functions. The method of Lyapunov-Krasovsky functionals is based on the fact that, when specifying the domain of definition of the Lyapunov function, the finite-dimensional phase space of initial positions of solutions is replaced by an infinite-dimensional functional space of prehistories of solutions. In contrast to the method of Lyapunov-Krasovsky functionals, the method of Lyapunov-Razumikhin functions is based on the fact that the finite-dimensional phase space of initial positions of solutions in the definition of the Lyapunov function remains the same, but the Lyapunov function is required to satisfy certain conditions, called Razumikhin conditions, which connect the properties of this function with the prehistories of solutions. In the work of T. Yoshizawa \cite{Io1}, using the method of Lyapunov-Krasovsky functionals, a theory of boundedness of solutions of functional-differential equations (FDEs) of retarded type was created, which generalizes the classical theory of T. Yoshizawa \cite{Io2} of boundedness of solutions of systems of ordinary differential equations (ODEs). Applications of the method of Lyapunov-Razumikhin functions to the Yoshizawa theory of boundedness of solutions of FDEs of retarded type were given in the monograph of J. Hale \cite{H}. On the other hand, in the works of K.S. Lapin (see, for example, \cite{Lap1}-\cite{Lap3}), on the basis of the method of Lyapunov functions, a theory of partial boundedness of solutions of systems of ODEs with partial control of initial conditions was developed. This theory generalizes the above-mentioned Yoshizawa theory of boundedness for systems of ODEs in the sense that if the part of the variables with respect to which the boundedness of solutions is studied coincides with the complete set of variables and, moreover, the controlled part of the coordinates of the initial conditions coincides with the complete set of coordinates of the initial conditions, then the theory of boundedness developed in the works of K.S. Lapin becomes the Yoshizawa theory of boundedness for systems of ODEs. Moreover, the theory of boundedness developed in the works of K.S. Lapin also generalizes, in the above-mentioned sense, the Rumyantsev-Oziraner theory \cite{Ru} of partial boundedness of solutions of systems of ODEs. In light of what has been said above, an interesting and important problem for theory and applications naturally arises: to construct, using the methods of Lyapunov-Krasovsky functionals and Lyapunov-Razumikhin functions, a theory of partial boundedness of solutions of FDEs of retarded type with partial control of prehistories, which, on the one hand, would generalize the Yoshizawa theory of boundedness for FDEs of retarded type and, on the other hand, would generalize the above-mentioned theory of partial boundedness of solutions of systems of ODEs with partial control of initial conditions.

In the present paper, for FDEs of retarded type, in terms of Lyapunov-Razumikhin functions, a sufficient condition for uniform partial boundedness of solutions of FDEs of retarded type with partial control of prehistories is obtained (Theorem 3.2). As corollaries, in terms of Lyapunov-Razumikhin functions, a sufficient conditions for uniform partial boundedness and uniform boundedness of solutions of FDEs of retarded type are obtained (Corollary 3.2 and Corollary 3.3). An example of the application of Theorem 3.2 to a concrete system of differential equations with positive constant delay is given.
\vspace{0.5cm}

\centerline{\bf 2. Preliminary information}
\vspace{0.5cm}

Let $C([-h;0],\mathbb{R}^n)$ be the linear space of all continuous mappings $\varphi:[-h;0]\to\mathbb{R}^n$, $n\geqslant 1$, considered with the norm
$\|\varphi\|_C=\max_{-h\leqslant\vartheta\leqslant 0}\|\varphi(\vartheta)\|$,
where $h>0$ is a fixed number and $\|\varphi(\vartheta)\|$ is the Euclidean norm of the vector $\varphi(\vartheta)\in\mathbb{R}^n$.
It is easy to see that any continuous mapping $x:[-h;A)\to\mathbb{R}^n$, where $A>0$ or $A=+\infty$, determines a continuous mapping $\overline{x}:[0;A)\to C([-h;0],\mathbb{R}^n)$, $\overline{x}(t)=x_t\in C([-h;0],\mathbb{R}^n)$, where $0\leqslant t<A$ and
the continuous mapping $x_t:[-h;0]\to\mathbb{R}^n$ is defined by the formula
$x_t(\vartheta)=x(t+\vartheta)$, $-h\leqslant \vartheta\leqslant 0$.
It is clear that $x_t(0)=x(t)$ and $x_t(-h)=x(t-h)$.

Consider now the functional-differential equation of retarded type
$$\dot{x}(t)=F(t,x_t),\eqno(2.1)$$
where $x(t)\in\mathbb{R}^n$, $t_0-h\leqslant t<+\infty$, $t_0\in\mathbb{R}^+$, $F:\mathbb{R}^+\times C([-h;0],\mathbb{R}^n)\to \mathbb{R}^n$ is any continuous mapping whose restriction to $[t_0;+\infty)\times C([-h;0],\mathbb{R}^n)$ stands in the right-hand side of equation $(2.1)$, $\dot{x}(t)$ is the right-hand derivative of the mapping $x(t)$, $t\geqslant t_0$, and the family of mappings $x_t:[-h;0]\to \mathbb{R}^n$, $t_0\leqslant t<+\infty$, is determined in the above-mentioned way from the mapping $x(t)$, $t_0-h\leqslant t<+\infty$.
The solution $x(t)$ of equation $(2.1)$ with initial conditions $(t_0,\varphi_0)\in \mathbb{R}^+\times C([-h;0],\mathbb{R}^n)$ will in what follows be denoted by $x(t,t_0,\varphi_0)$. The mapping $x_t$ corresponding to the solution $x(t,t_0,\varphi_0)$ will be denoted by $x_t(t_0,\varphi_0)$.
The mapping $x_{t_0}(t_0,\varphi_0)=\varphi_0:[-h;0]\to\mathbb{R}^n$ is called the prehistory of the solution $x(t,t_0,\varphi_0)$ from the time moment $t_0-h$ to the time moment $t_0$ or, more briefly, the prehistory of this solution.

In what follows, we shall always assume that the continuous mapping $F(t,\varphi)$, which determines the right-hand side of equation $(2.1)$, satisfies a local Lipschitz condition with respect to the variable $\varphi$. The continuity of the mapping $F(t,\varphi)$ and the fulfillment of the indicated Lipschitz condition for this mapping ensure \cite{H}, respectively, the existence and uniqueness of the solution $x(t,t_0,\varphi_0)$ of equation $(2.1)$ with any given initial conditions $(t_0,\varphi_0)\in \mathbb{R}^+\times C([-h;0],\mathbb{R}^n)$.

Many examples of functional-differential equations of the form $(2.1)$ arise from the consideration of differential equations with positive constant time delay. Indeed, consider the differential equation
$$\dot{x}(t)=f(t,x(t),x(t-h))\eqno(2.2)$$
with constant delay $h>0$, where $x(t)\in\mathbb{R}^n$, $t_0-h\leqslant t<+\infty$, $t_0\in\mathbb{R}^+$, $\dot{x}(t)$ is the right-hand derivative of the mapping $x(t)$, $t\geqslant t_0$, and the mapping $f:\mathbb{R}^+\times\mathbb{R}^n\times\mathbb{R}^n\to \mathbb{R}^n$ is any continuous mapping whose restriction to $[t_0;+\infty)\times\mathbb{R}^n\times\mathbb{R}^n$ stands in the right-hand side of equation $(2.2)$. It is easy to see that every differential equation $(2.2)$ with constant delay $h>0$ determines a functional-differential equation of retarded type $\dot{x}(t)=F(t,x_t)$,
where the mapping $F:\mathbb{R}^+\times C([-h;0],\mathbb{R}^n)\to \mathbb{R}^n$ is defined by the formula
$F(t,\varphi)=f(t,\varphi(0),\varphi(-h))$.

Consider now, for any continuous functional $V(t,\varphi)$ and solution
$x(\tau,t,\varphi)$ of equation $(2.1)$ with any initial conditions $(t,\varphi)\in \mathbb{R}^+\times C([-h;0]$, the continuous function $v(\tau)=V(\tau,x_\tau(t,\varphi))$, $\tau\geqslant t$. The derivative $\dot{V}(t,\varphi)$ of the continuous functional $V:\mathbb{R}^+\times C([-h;0],\mathbb{R}^n)\to\mathbb{R}$
along equation $(2.1)$ is defined as the mapping $\dot{V}:\mathbb{R}^+\times C([-h;0],\mathbb{R}^n)\to\mathbb{R}\cup\{\pm\infty\}$ given by the following formula:
$$\dot{V}(t,\varphi)=v'^+(\tau)|_{\tau=t}=v'^+(t)=
\overline{\lim_{\delta\to\, 0^+}}\,\,\frac{1}{\delta}\left\{V(t+\delta,x_{t+\delta}(t,\varphi))-V(t,\varphi)\right\},\eqno(2.3)$$
where $v'^+(\tau)$ is the upper right derivative (see, for example, \cite{R}) of the continuous function $v(\tau)$.

Note now that for any continuous function $f:\mathbb{R}\times\mathbb{R}^n\to\mathbb{R}$ a continuous functional
$U_{\!f}:\mathbb{R}^+\times C([-h;0],\mathbb{R}^n)\to\mathbb{R}$, $U_{\!f}(t,\varphi)=f(t,\varphi(0))$, is defined. The derivative $f'(t,\varphi)$ of the continuous function $f:\mathbb{R}\times\mathbb{R}^n\to\mathbb{R}$ along equation $(2.1)$ is defined as the mapping $f':\mathbb{R}^+\times C([-h;0],\mathbb{R}^n)\to\mathbb{R}\cup\{\pm\infty\}$ given by the formula
$f'(t,\varphi)=\dot{U}_{\!f}(t,\varphi)$.
It is easy to see that if the continuous function $f(t,x)$ is continuously differentiable, then the derivative $f'(t,\varphi)$ of this function along equation $(2.1)$ is computed by the formula
$$f'(t,\varphi)=\frac{\partial f(t,\varphi(0))}{\partial t}+\sum_{i=1}^n\frac{\partial f(t,\varphi(0))}{\partial(\varphi_i(0))}\cdot F_i(t,\varphi),\eqno(2.4)$$
where $F(t,\varphi)=(F_1(t,\varphi),\dots,F_n(t,\varphi))$ is the continuous mapping which determines the right-hand side of equation $(2.1)$.
\vspace{0.5cm}

\centerline{\bf 3. Main part}
\vspace{0.5cm}

Let us first recall \cite{Io1} the concept of uniform boundedness of solutions of equation $(2.1)$. Solutions of equation $(2.1)$ are said to be uniformly bounded if for every number
$\alpha\geqslant 0$ there exists a number $\beta=\beta(\alpha)>\alpha$ such that for every solution $x(t,t_0,\varphi_0)$, where $\|\varphi_0\|_C\leqslant\alpha$,
of equation $(2.1)$ the condition
$\|x_t(t_0,\varphi_0)\|_C\leqslant\beta$ is satisfied for all $t\geqslant t_0$.
It is easy to see that the concept of uniform boundedness of solutions of equation $(2.1)$ is equivalent to the fact that for every number
$\alpha\geqslant 0$ there exists a $\beta=\beta(\alpha)>\alpha$ such that for every solution $x(t,t_0,\varphi_0)$, where
$\|\varphi_0\|_C\leqslant\alpha$, of equation $(2.1)$ the condition $\|x(t,t_0,\varphi_0)\|\leqslant\beta$ is satisfied for all $t\geqslant t_0$.

In what follows, for every element $x=(x_1,\dots,x_n)\in\mathbb{R}^n$, $n\geqslant 1$, and any
integer $1\leqslant k\leqslant n$
we shall use the notation $y=(x_1,\dots,x_k)\in\mathbb{R}^k$. Moreover, in what follows, for every $\varphi=(\varphi_1,\dots,\varphi_n)\in C([-h;0],\mathbb{R}^n)$ and any integer $1\leqslant s\leqslant n$ we shall use the notation $\varphi^{(s)}=(\varphi_1,\dots,\varphi_s)\in C([-h;0],\mathbb{R}^s)$.

Let us now recall \cite{Lap4} the concept of uniform partial boundedness of solutions of equation $(2.1)$, which generalizes the concept of uniform boundedness of solutions of equation $(2.1)$ considered above.
Solutions of equation $(2.1)$ are said to be uniformly bounded with respect to a part of the variables
$y=(x_1,\dots,x_k)$, $1\leqslant k\leqslant n$, or, more briefly, uniformly
$y$-bounded, if for every number
$\alpha\geqslant 0$ there exists a number $\beta=\beta(\alpha)>\alpha$ such that for
every solution $x(t,t_0,\varphi_0)$, $\|\varphi_0\|_C\leqslant \alpha$, of equation $(2.1)$ the condition
$\|y_t(t_0,\varphi_0)\|_C\leqslant\beta$ is satisfied for all $t\geqslant t_0$, where $y_t(t_0,\varphi_0)=x_t(t_0,\varphi_0)^{(k)}$.
It is clear that if in the definition of uniform $y$-boundedness of solutions of equation $(2.1)$ we set $k=n$, then
we obtain the definition of uniform boundedness of solutions of equation $(2.1)$. Moreover, 
it is easy to see that the concept of uniform $y$-boundedness of solutions of equation $(2.1)$ is equivalent to the fact that for every number $\alpha\geqslant 0$ there exists a number $\beta=\beta(\alpha)>\alpha$ such that for every solution $x(t,t_0,\varphi_0)$
of equation $(2.1)$, where $\|\varphi_0\|_C\leqslant \alpha$, the condition $\|y(t,t_0,\varphi_0)\|\leqslant\beta$ is satisfied for all $t\geqslant t_0$.

Let us now recall \cite{Lap4} the concept of uniform partial boundedness of solutions of equation $(2.1)$ with partial control of prehistories, which generalizes the concept of uniform $y$-boundedness of solutions of equation $(2.1)$ considered above.
Solutions of equation $(2.1)$ are said to be uniformly bounded with respect to a part of the variables
$y=(x_1,\dots,x_k)$, where $1\leqslant k\leqslant n$, with partial control of prehistories $\varphi^{(m)}_0=((\varphi_0)_1,\dots,(\varphi_0)_m)\in C([-h;0],\mathbb{R}^m)$, where $k\leqslant m\leqslant n$,
or, more briefly, uniformly
$y$-bounded with $\varphi^{(m)}_0$-control, if for every number
$\alpha\geqslant 0$ there exists a number $\beta=\beta(\alpha)>\alpha$ such that for
every solution $x(t,t_0,\varphi_0)$, where $\|\varphi^{(m)}_0\|_C\leqslant \alpha$, of equation $(2.1)$ the condition
$\|y_t(t_0,\varphi_0)\|_C\leqslant\beta$ is satisfied for all $t\geqslant t_0$.
It is clear that if in the definition of uniform $y$-boundedness with $\varphi^{(m)}_0$-control of solutions of equation $(2.1)$ we set $m=n$, then we obtain the definition of uniform $y$-boundedness of solutions of equation $(2.1)$. Moreover, 
it is easy to see that the concept of uniform $y$-boundedness with $\varphi^{(m)}_0$-control of solutions of equation $(2.1)$ is equivalent to the fact that for every number $\alpha\geqslant 0$ there exists a $\beta=\beta(\alpha)>\alpha$ such that for every solution $x(t,t_0,\varphi_0)$, where $\|\varphi^{(m)}_0\|_C\leqslant \alpha$, of equation $(2.1)$ the condition $\|y(t,t_0,\varphi_0)\|\leqslant\beta$ is satisfied for all $t\geqslant t_0$.

In what follows, by $\mathcal{K}$ we shall denote the set of all non-decreasing functions of the form $u:\mathbb{R}^+\to\mathbb{R}^+$.

In the work \cite{Lap4}, the following sufficient condition for uniform $y$-boundedness with $\varphi^{(m)}_0$-control of solutions of equation $(2.1)$ was obtained in terms of Lyapunov-Krasovsky functionals.

{\bf Theorem 3.1}.\,\cite{Lap4} Suppose that for equation $(2.1)$ there exist a continuous functional $V:\mathbb{R}^+\times C([-h;0],\mathbb{R}^n)\to\mathbb{R}$ (Lyapunov-Krasovsky functional), functions $b(r),a(r)\in{\cal K}$, where $b(r)\to +\infty$ as $r\to +\infty$, and integers $1\leqslant k\leqslant m\leqslant n$ such that the following conditions are satisfied:

1) $b(\|\varphi^{(k)}(0)\|)\leqslant V(t,\varphi)\leqslant a(\|\varphi^{(m)}\|_C)$ for all $(t,\varphi)\in\mathbb{R}^+\times C([-h;0],\mathbb{R}^n)$;

2) $\dot{V}(t,\varphi)\leqslant 0$ for all $(t,\varphi)\in\mathbb{R}^+\times C([-h;0],\mathbb{R}^n)$.

\noindent Then the solutions of equation $(2.1)$ are uniformly $y$-bounded with $\varphi^{(m)}_0$-control.~~~$\blacksquare$

If in the statement of Theorem 3.1 we set $m=n$, then we obtain the following statement, which gives sufficient conditions for uniform $y$-boundedness of
solutions of equation $(2.1)$ in terms of Lyapunov-Krasovsky functionals.

{\bf Corollary 3.1}.\,\cite{Lap4} Suppose that for equation $(2.1)$ there exist a continuous functional $V:\mathbb{R}^+\times C([-h;0],\mathbb{R}^n)\to\mathbb{R}$ (Lyapunov-Krasovsky functional),
functions $b(r),a(r)\in{\cal K}$, where $b(r)\to +\infty$ as $r\to +\infty$, and an integer $1\leqslant k\leqslant n$ such that the following conditions are satisfied:

1) $b(\|\varphi^{(k)}(0)\|)\leqslant V(t,\varphi)\leqslant a(\|\varphi\|_C)$ for all $(t,\varphi)\in\mathbb{R}^+\times C([-h;0],\mathbb{R}^n)$;

2) $\dot{V}(t,\varphi)\leqslant 0$ for all $(t,\varphi)\in\mathbb{R}^+\times C([-h;0],\mathbb{R}^n)$.

\noindent Then the solutions of equation $(2.1)$ are uniformly $y$-bounded.~~~$\blacksquare$

If in the statement of Theorem 3.1 we set $k=m=n$, then this theorem becomes the theorem of T. Yoshizawa from the work \cite{Io1}, which gives sufficient conditions for uniform boundedness of
solutions of equation $(2.1)$ in terms of Lyapunov-Krasovsky functionals.

Let us consider an example of the application of Theorem 3.1. Let a system of differential equations be given
$$\left\{\begin{array}{l}
\dot{x}_1(t)=-2x_1(t)+x_1(t-h)+x_1(t)\sin^2(x_2(t-h))\\
\dot{x}_2(t)=x_1(t)+x_1^2(t-h)+x_2(t-h)\\
\end{array}\right.,\quad t\in\mathbb{R}^+,$$
with constant delay $h>0$. Let us show, using Theorem 3.1, that the solutions of this system are uniformly $y$-bounded with $\varphi^{(m)}_0$-control, where $k=1$, $m=1$ and $y=(x_1)$, $\varphi^{(1)}_0=((\varphi_0)_1)$. Let us define for the given system the Lyapunov-Krasovsky functional
$V:\mathbb{R}^+\times C([-h;0],\mathbb{R}^2)\to\mathbb{R}$, by setting
$$V(t,\varphi)=\varphi_1^2(0)+\int_{-h}^0\varphi_1^2(\vartheta)d\vartheta,\quad \varphi=(\varphi_1,\varphi_2)\in C([-h;0],\mathbb{R}^2).$$
Obviously, for all $(t,\varphi)\in \mathbb{R}^+\times C([-h;0],\mathbb{R}^2)$ the inequalities
$\|\varphi^{(1)}(0)\|^2\leqslant V(t,\varphi)\leqslant (1+h)\|\varphi^{(1)}\|_C^2,$
are valid, since $\varphi_1^2(0)=\|\varphi^{(1)}(0)\|^2\leqslant \|\varphi^{(1)}\|_C^2$ and
$$\max_{-h\leqslant\vartheta\leqslant 0}\varphi_1^2(\vartheta)=\max_{-h\leqslant\vartheta\leqslant 0}\|\varphi^{(1)}(\vartheta)\|^2=\|\varphi^{(1)}\|_C^2.$$
Therefore, if as the
functions $b(r),a(r)\in{\cal K}$ we take, respectively, the functions $b(r)=r^2$ and $a(r)=(1+h)r^2$, then condition 1) of Theorem 3.1 is satisfied. Consider now
the derivative $\dot{V}(t,\varphi)=v'(\tau)|_{\tau=t}=v'(t)$ along the given system, where
$$v(\tau)=V(\tau,x_\tau)=x_1^2(\tau)+\int_{-h}^0x_1^2(\tau+\vartheta)d\vartheta=x_1^2(\tau)+\int_{\tau-h}^\tau x_1^2(s)ds$$
and $x(\tau,t,\varphi)=(x_1(\tau),x_2(\tau))$ is the solution of the given system with initial conditions $(t,\varphi)$. For the derivative $v'(t)$ we have
$$v'(t)=2x_1(t)\dot{x}_1(t)+x_1^2(t)-x_1^2(t-h)=$$
$$=2x_1(t)(-2x_1(t)+x_1(t-h)+x_1(t)\sin^2(x_2(t-h)))+x_1^2(t)-x_1^2(t-h)=$$
$$=-4x_1^2+2x_1(t)x_1(t-h)+2x_1^2(t)\sin^2(x_2(t-h))+x_1^2(t)-x_1^2(t-h)\leqslant 0,$$
since for all $t\in\mathbb{R}^+$ the inequalities
$$2x_1(t)x_1(t-h)\leqslant x_1^2(t)+x_1^2(t-h),\quad x_1^2(t)\sin^2(x_2(t-h))\leqslant x_1^2(t)$$ hold.
From this we obtain that for all $(t,\varphi)\in\mathbb{R}^+\times C([-h;0],\mathbb{R}^2)$ the inequality
$\dot{V}(t,\varphi)\leqslant 0$ is valid, i.e., condition 2) of Theorem 3.1 is satisfied. Thus, for the given system all conditions of Theorem 3.1 are satisfied and, consequently, the solutions of this system
are uniformly $(x_1)$-bounded with $\varphi^{(1)}_0$-control.~~~$\blacktriangledown$

In what follows, for any continuous function $f:\mathbb{R}\times\mathbb{R}^n\to\mathbb{R}$, any $t\in\mathbb{R}$ and any function $\mu(r)\in{\mathcal K}$
we shall denote by $\Omega_{\,t}(f,\mu)$ the following subset:
$$\Omega_{\,t}(f,\mu)=\{\varphi\in C([-h;0],\mathbb{R}^n)\mid f(t+\vartheta,\varphi(\vartheta))\leqslant \mu(f(t,\varphi(0))), -h\leqslant\vartheta\leqslant 0\}.$$
Moreover, for every element
$x=(x_1,\dots,x_n)\in\mathbb{R}^n$ and any integers
$1\leqslant k\leqslant m\leqslant n$ in what follows we shall
use the notations $y=(x_1,\dots,x_k)\in\mathbb{R}^k$ and $z=(x_1,\dots,x_m)\in\mathbb{R}^m$.

Let us now formulate and prove a sufficient condition for uniform $y$-boundedness with $\varphi^{(m)}_0$-control of solutions of equation $(2.1)$ in terms of Lyapunov-Razumikhin functions.

{\bf Theorem 3.2}. Suppose that for equation $(2.1)$ there exist
a continuous function $f:\mathbb{R}\times\mathbb{R}^n\to\mathbb{R}$ (Lyapunov-Razumikhin function),
integers $1\leqslant k\leqslant m\leqslant n$ and functions $b(r),a(r),\mu(r)\in\mathcal{K}$, where $b(r)\to +\infty$ as $r\to +\infty$ and $\mu(r)\geqslant r$, $r\in\mathbb{R}^+$, for which the following conditions are satisfied:

1) $b(\|y\|)\leqslant f(t,x)\leqslant a(\|z\|)$ for all $(t,x)\in\mathbb{R}^+\times\mathbb{R}^n$;

2) $f'(t,\varphi)\leqslant 0$ for all $(t,\varphi)\in\mathbb{R}^+\times \Omega_{\,t}(f,\mu)$.

\noindent Then the solutions of equation $(2.1)$ are uniformly $y$-bounded with $\varphi^{(m)}_0$-control.

{\bf Proof}. Let us define, for the continuous function $f:\mathbb{R}\times\mathbb{R}^n\to\mathbb{R}$, the functional $V_{f}:\mathbb{R}^+\times C([-h;0],\mathbb{R}^n)\to\mathbb{R}$, by setting
$$V_f(t,\varphi)=\max_{-h\leqslant\vartheta\leqslant 0}f(t+\vartheta,\varphi(\vartheta)).$$
Let us show that, under all the requirements of the theorem being proved, the functional $V_f(t,\varphi)$ satisfies all the requirements of Theorem 3.1.

Let us first show that the functional $V_f(t,\varphi)$ is continuous, i.e., let us show that for any point $(t_0, \varphi_0) \in \mathbb{R}^+ \times C([-h;0], \mathbb{R}^n)$ and any number $\varepsilon > 0$ there exists a number $\delta>0$ such that from the conditions
$|t - t_0|<\delta$ and $\|\varphi-\varphi_0\|_C<\delta$ it follows that
$|V_f(t,\varphi) - V_f(t_0,\varphi_0)| < \varepsilon$. Since the function $f(t,x)$ is continuous on $\mathbb{R}\times\mathbb{R}^n$ and the subset
$$K =\{(t_0+\vartheta+s,\varphi_0(\vartheta)+w)
\mid\vartheta\in [-h,0],\;|s|\leqslant 1,\;\|w\|\leqslant 1\}\subset\mathbb{R}\times \mathbb{R}^n$$
is compact, the function $f(t,x)$ is uniformly continuous on $K$, i.e., for any $\varepsilon>0$ there exists an $\eta>0$ such that for any $(t,x),(t',x')\in K$ satisfying the condition $|t - t'|+\|x - x'\|<\eta$, the condition $|f(t,x) - f(t',x')|<\varepsilon$ is satisfied. Let us now choose $\delta>0$ such that $\delta<\min(1, \eta/2)$.
Let $|t - t_0| < \delta$ and $\|\varphi - \varphi_0\|_C < \delta$. Then for any $\vartheta \in [-h,0]$ we obtain
$$|(t+\vartheta)-(t_0+\vartheta)|+\|\varphi(\vartheta)-\varphi_0(\vartheta)\|
\leqslant |t - t_0|+\|\varphi-\varphi_0\|_C<2\delta<\eta$$
and, moreover, we have $(t+\vartheta, \varphi(\vartheta))\in K$, since $|(t+\vartheta)-(t_0+\vartheta)|<\delta < 1$ and $\|\varphi(\vartheta)-\varphi_0(\vartheta)\|<\delta< 1$. Suppose now that
$$V_f(t,\varphi)=\max_{-h\leqslant\vartheta\leqslant 0}f(t+\vartheta,\varphi(\vartheta))=f(t+\vartheta_0, \varphi(\vartheta_0)),$$
i.e., $\vartheta_0\in [-h;0]$ is a maximum point.
Then we have
$$V_f(t,\varphi) - V_f(t_0,\varphi_0)
\leqslant f(t+\vartheta_0,\varphi(\vartheta_0))-f(t_0+\vartheta_0,\varphi_0(\vartheta_0)).$$
Since $(t+\vartheta_0,\varphi(\vartheta_0)),
(t_0+\vartheta_0,\varphi_0(\vartheta_0))\in K$ and
$|(t+\vartheta)-(t_0+\vartheta)|+\|\varphi(\vartheta)-\varphi_0(\vartheta)\|<\eta$, we obtain the inequality
$f(t+\vartheta_0,\varphi(\vartheta_0))-f(t_0+\vartheta_0,\varphi_0(\vartheta_0))<\varepsilon$ and, consequently, we have
the inequality $V_f(t,\varphi) - V_f(t_0,\varphi_0)<\varepsilon$. Analogously, the validity of the inequality $V(t_0,\varphi_0)-V(t,\varphi)<\varepsilon$ is verified. Thus, we have $|V_f(t,\varphi)-V_f(t_0,\varphi_0)|<\varepsilon$ and, consequently, the functional $V_f(t,\varphi)$ is continuous.

Let us now show that $\dot{V}_f(t,\varphi)\leqslant 0$ for all $(t,\varphi)\in\mathbb{R}^+\times C([-h;0],\mathbb{R}^n)$. Let $(t,\varphi)$ be any fixed element from $\mathbb{R}^+\times C([-h;0],\mathbb{R}^n)$ and, moreover, let
$V_f(t,\varphi)=\max_{-h\leqslant\vartheta\leqslant 0}f(t+\vartheta,\varphi(\vartheta))=f(t+\vartheta_0, \varphi(\vartheta_0))$,
i.e., $\vartheta_0\in [-h;0]$ is a maximum point.

Consider first the case when $\vartheta_0=0$. It is easy to see that in this case we have $f(t+\vartheta,\varphi(\vartheta))\leqslant f(t,\varphi(0))=V_f(t,\varphi)$, $-h\leqslant\vartheta\leqslant 0$. In order to obtain in this case the required estimate $\dot{V}_f(t,\varphi)\leqslant 0$, let us consider in formula $(2.3)$, for sufficiently small $\delta>0$, the term
$$V_f(t+\delta,x_{t+\delta}(t,\varphi))=\max_{-h\leqslant\vartheta\leqslant 0}f(t+\delta+\vartheta,x(t+\delta+\vartheta,t,\varphi)).$$
Let us first estimate the number $A=\max_{-h\leqslant\vartheta\leqslant -\delta}f(t+\delta+\vartheta,x(t+\delta+\vartheta,t,\varphi))$.
Since for $-h\leqslant\vartheta\leqslant -\delta$ we have $\delta+\vartheta\in [-h+\delta;0]\subset [-h;0]$, we
obtain the inequality
$$f(t+\delta+\vartheta,x(t+\delta+\vartheta,t,\varphi))=f(t+(\delta+\vartheta),\varphi(\delta+\vartheta))\leqslant f(t,\varphi(0))=V_f(t,\varphi).$$
From this inequality we obtain the required estimate $A\leqslant V_f(t,\varphi)$. Let us now estimate the number
$B=\max_{-\delta\leqslant\vartheta\leqslant 0}f(t+\delta+\vartheta,x(t+\delta+\vartheta,t,\varphi))$.
Using the above-mentioned inequality $f(t+\vartheta,\varphi(\vartheta))\leqslant f(t,\varphi(0))=V_f(t,\varphi)$, $-h\leqslant\vartheta\leqslant 0$, and the properties of the function $\mu(r)$, we obtain the inequality $f(t+\vartheta,\varphi(\vartheta))\leqslant \mu(f(t,\varphi(0)))$, $-h\leqslant \vartheta\leqslant 0$, i.e., we obtain $(t,\varphi)\in\mathbb{R}^+\times\Omega_{\,t}(f,\mu)$. From this, using condition 2) of the theorem, we have $f'(t,\varphi)\leqslant 0$. From the inequality $f'(t,\varphi)\leqslant 0$ and formula $(2.4)$ it follows that for any $\varepsilon>0$ there exists a $\delta_1>0$ such that for all $0<\delta<\delta_1$ the inequality $f(t+\delta,x(t+\delta,t,\varphi))<f(t,\varphi(0))+\varepsilon\delta$ is valid. Using this inequality, we obtain for all $0\leqslant\delta+\vartheta\leqslant\delta_1$ the inequality
$f(t+(\vartheta+\delta),x(t+(\vartheta+\delta),t,\varphi))\leqslant V_f(t,\varphi)+\varepsilon\delta$. From this inequality we obtain for all $0<\delta<\delta_1$
the required estimate $B\leqslant V_f(t,\varphi)+\varepsilon\delta$. From the estimates obtained above for the numbers $A$ and $B$ it follows that
$$V_f(t+\delta,x_{t+\delta}(t,\varphi))=\max(A,B)\leqslant V_f(t,\varphi)+\varepsilon\delta$$
for all $0<\delta<\delta_1$. From this, using formula $(2.3)$, we obtain $\dot{V}_f(t,\varphi)\leqslant 0$. Thus, it is shown that in the case $\vartheta_0=0$ for all $(t,\varphi)\in\mathbb{R}^+\times C([-h;0],\mathbb{R}^n)$ the inequality $\dot{V}_f(t,\varphi)\leqslant 0$ is valid.

Consider now the case when $-h\leqslant\vartheta_0<0$. In this case, without loss of generality, we may assume that $f(t+\vartheta_0, \varphi(\vartheta_0))>f(t,\varphi(0))$, since otherwise, i.e., in the case $f(t+\vartheta_0, \varphi(\vartheta_0))=f(t,\varphi(0))$, the point $\vartheta=0$ is a maximum point, and this case was considered above. So, let $-h\leqslant\vartheta_0<0$ and $f(t+\vartheta_0, \varphi(\vartheta_0))>f(t,\varphi(0))$. Consider for this case the nonempty set of maximum points
$$M=\{\vartheta\in[-h;0]\mid f(t+\vartheta,\varphi(\vartheta))=V_f(t,\varphi)=f(t+\theta_0,\varphi(\theta_0))\}.$$
Since $0\not\in M$ and the set $M$ is a compact subset of $[-h;0]$, we have $\sup M<0$. From this it follows that there exists an $\eta>0$ such that $\sup M<-\eta$, i.e.,
$M\subset [-h,-\eta)$. From this it follows that for any $\vartheta\in [-\eta;0]$ the inequality
$f(t+\vartheta,\varphi(\vartheta))<V_f(t,\varphi)$ holds.
Since the function $f(t+\vartheta,\varphi(\vartheta))$ of the variable $\vartheta$ is continuous on the compact set $[-\eta;0]$, it
attains on $[-\eta;0]$ its maximum and, consequently, we have
$\max_{-\eta\leqslant\vartheta\leqslant 0} f(t+\vartheta,\varphi(\vartheta))<V_f(t,\varphi)$.
Consider now the continuous function
$g:[0;\delta_1]\times [-\eta;0]\to\mathbb{R}$ defined by the formula
$g(\delta,\vartheta)=f(t+\delta+\vartheta,\,x(t+\delta+\vartheta,t,\varphi))$, where $\delta_1>0$ is some fixed number and $x(\tau,t,\varphi)$ is the solution of equation $(2.1)$ with initial conditions $(t,\varphi)$.
From the inequality $\max_{-\eta\leqslant\vartheta\leqslant 0} f(t+\vartheta,\varphi(\vartheta))<V_f(t,\varphi)$ it follows that
$$g(0,\vartheta)=f(t+\vartheta,x(t+\vartheta,t,\varphi))=$$
$$=f(t+\vartheta,\varphi(\vartheta))\leqslant \max_{-\eta\leqslant\vartheta\leqslant 0} f(t+\vartheta,\varphi(\vartheta))<V_f(t,\varphi)$$
for all $\vartheta\in [-\eta;0]$. Since the function $g(\delta,\vartheta)$ is continuous on the compact set $[0;\delta_1]\times [-\eta;0]$, this function is uniformly continuous on this compact set. From the inequality $g(0,\vartheta)<V_f(t,\varphi)$, $\vartheta\in [-\eta;0]$, and the uniform continuity of the function $g(\delta,\vartheta)$ on $[0;\delta_1]\times [-\eta;0]$ it follows that there exists a $0<\delta_2<\delta_1$ such that for all $(\delta,\vartheta)\in [0;\delta_2]\times[-\eta;0]$ the inequality
$$g(\delta,\vartheta)=
f(t+\delta+\vartheta,\,x(t+\delta+\vartheta))<V_f(t,\varphi)$$ holds.
Let us set $\delta_0=\min(\delta_2,\eta)$. Since $[0,\delta_0]\subseteq [0;\delta_2]$, the inequality $g(\delta,\vartheta)<V_f(t,\varphi)$ is valid for all $(\delta,\vartheta)\in [0;\delta_0]\times[-\eta;0]$.
Let us now estimate the function $g(\delta,\vartheta)$ on the set $[0;\delta_0]\times [-h;-\eta)$. Since for any pair $(\delta,\vartheta)\in [0;\delta_0]\times [-h;-\eta)$ the inequality $t+\delta+\vartheta\leqslant t$ holds, we have $x(t+\delta+\vartheta,t,\varphi)=\varphi(\delta+\vartheta)$. From this we obtain
$$g(\delta,\vartheta)=f(t+\delta+\vartheta,x(t+\delta+\vartheta,t,\varphi))=f(t+(\delta+\vartheta),\varphi(\delta+\vartheta))\leqslant V_f(t,\varphi),$$ since $\delta+\vartheta\in[-h+\delta,-\eta+\delta]\subset [-h;0]$ and $V_f(t,\varphi)=\max_{-h\leqslant s\leqslant 0}f(t+s,\varphi(s))$. Combining the estimates of the function $g(\delta,\vartheta)$ obtained above on the sets $[0;\delta_0]\times [-h;-\eta)$ and $[0;\delta_0]\times [-\eta;0]$, we have $g(\delta,\vartheta)\leqslant V_f(t,\varphi)$ for all $(\delta,\vartheta)\in [0;\delta_0]\times [-h;0]$
and, consequently, for any $\delta\in [0;\delta_0]$ we obtain the inequality
$$V_f(t+\delta,x_{t+\delta}(t,\varphi))=\max_{-h\leqslant\vartheta\leqslant 0}f(t+\delta+\vartheta,x_{t+\delta}(t,\varphi)(\vartheta))=$$
$$=\max_{-h\leqslant\vartheta\leqslant 0}f(t+\delta+\vartheta,x(t+\delta+\vartheta,t,\varphi))=\max_{-h\leqslant\vartheta\leqslant 0}g(\delta,\vartheta)\leqslant V_f(t,\varphi).$$
Using this inequality and formula $(2.3)$, we have $\dot{V}_f(t,\varphi)\leqslant 0$. Summing up the considerations of the cases $\vartheta_0=0$ and $-h\leqslant\vartheta_0<0$ carried out above and taking into account that in these considerations the fixed element $(t,\varphi)\in\mathbb{R}^+\times C([-h;0],\mathbb{R}^n)$ is arbitrary, we obtain $\dot{V}_f(t,\varphi)\leqslant 0$ for all $(t,\varphi)\in\mathbb{R}^+\times C([-h;0],\mathbb{R}^n)$.

Let us now show that for all $(t,\varphi)\in\mathbb{R}^+\times C([-h;0],\mathbb{R}^n)$ the double inequality $b(\|\varphi^{(k)}(0)\|)\leqslant V_f(t,\varphi)\leqslant a(\|\varphi^{(m)}\|_C)$ holds. Indeed, since
$$f(t,\varphi(0))\leqslant \max_{-h\leqslant\vartheta\leqslant 0}f(t+\vartheta,\varphi(\vartheta))=V_f(t,\varphi),$$ using the left inequality from condition 1) of the theorem we obtain the double inequality $b(\|\varphi^{(k)}(0)\|)\leqslant f(t,\varphi(0))\leqslant V_f(t,\varphi)$ for all $(t,\varphi)\in\mathbb{R}^+\times C([-h;0],\mathbb{R}^n)$. Suppose now that $V_f(t,\varphi)=f(t+\vartheta_0,\varphi(\vartheta_0))$, i.e., $\vartheta_0\in [-h;0]$ is a maximum point. Then, using the right inequality from condition 1) of the theorem, we obtain $V_f(t,\varphi)=f(t+\vartheta_0,\varphi(\vartheta_0))\leqslant a(\|\varphi^{(m)}(\vartheta_0)\|)$. From this we have $V_f(t,\varphi)\leqslant a(\|\varphi^{(m)}\|_C)$ for all $(t,\varphi)\in\mathbb{R}^+\times C([-h;0],\mathbb{R}^n)$, since $\|\varphi^{(m)}(\vartheta_0)\|\leqslant \|\varphi^{(m)}\|_C$ and $a(r)\in{\cal K}$. Summing up what has been said above, we obtain the validity of the double inequality $b(\|\varphi^{(k)}(0)\|)\leqslant V_f(t,\varphi)\leqslant a(\|\varphi^{(m)}\|_C)$
for all $(t,\varphi)\in\mathbb{R}^+\times C([-h;0],\mathbb{R}^n)$.

Summing up the considerations carried out above, we conclude that the functional $V_f(t,\varphi)$ satisfies all the requirements of Theorem 3.1 and, consequently, the solutions of equation $(2.1)$ are uniformly $y$-bounded with $\varphi^{(m)}_0$-control.~~~$\blacksquare$

If in the statement of Theorem 3.2 we set $m=n$, then we obtain the following statement, which gives sufficient conditions for uniform $y$-boundedness of
solutions of equation $(2.1)$ in terms of Lyapunov-Razumikhin functions.

{\bf Corollary 3.2}. Suppose that for equation $(2.1)$ there exist
a continuous function $f:\mathbb{R}\times\mathbb{R}^n\to\mathbb{R}$ (Lyapunov-Razumikhin function),
an integer $1\leqslant k\leqslant n$ and functions $b(r),a(r),\mu(r)\in\mathcal{K}$, where $b(r)\to +\infty$ as $r\to +\infty$ and $\mu(r)\geqslant r$, $r\in\mathbb{R}^+$, for which the following conditions are satisfied:

1) $b(\|y\|)\leqslant f(t,x)\leqslant a(\|x\|)$ for all $(t,x)\in\mathbb{R}^+\times\mathbb{R}^n$;

2) $f'(t,\varphi)\leqslant 0$ for all $(t,\varphi)\in\mathbb{R}^+\times \Omega_{\,t}(f,\mu)$.

\noindent Then the solutions of equation $(2.1)$ are uniformly $y$-bounded.~~~$\blacksquare$

If in the statement of Theorem 3.2 we set $k=m=n$, then we obtain the following statement, which gives sufficient conditions for uniform boundedness of
solutions of equation $(2.1)$ in terms of Lyapunov-Razumikhin functions.

{\bf Corollary 3.3}. Suppose that for equation $(2.1)$ there exist
a continuous function $f:\mathbb{R}\times\mathbb{R}^n\to\mathbb{R}$ (Lyapunov-Razumikhin function) and
functions $b(r)\in{\cal K}$, $a(r)\in{\cal K}$ for which the following conditions are satisfied:

1) $b(\|x\|)\leqslant f(t,x)\leqslant a(\|x\|)$ for all $(t,x)\in\mathbb{R}^+\times\mathbb{R}^n$;

2) $f'(t,\varphi)\leqslant 0$ for all $(t,\varphi)\in\mathbb{R}^+\times \Omega_{\,t}(f,\mu)$.

\noindent Then the solutions of equation $(2.1)$ are uniformly bounded.~~~$\blacksquare$

In conclusion of this section, let us consider an example of the application of Theorem 3.2. Let a system of differential equations be given
$$\left\{\begin{array}{l}
\dot{x}_1(t)=-x_1(t)+x_1(t-h)\sin^2(x_2(t-h))\\
\dot{x}_2(t)=-x_2(t)+x_2(t-h)+x_1(t-h)\\
\end{array}\right.,\quad t\in\mathbb{R}^+,$$
with constant delay $h>0$. Let us show, using Theorem 3.2, that the solutions of this system are uniformly $y$-bounded with $\varphi^{(m)}_0$-control, where $k=1$, $m=1$ and $y=(x_1)$, $\varphi^{(1)}_0=((\varphi_0)_1)$. Let us take as the Lyapunov-Razumikhin function for the given system the function $f(t,x_1,x_2)=x_1^2$. Obviously, for all $(t,x)\in \mathbb{R}^+\times \mathbb{R}^2$ the double inequality $b(\|y\|)\leqslant f(t,x)\leqslant a(\|z\|)$ holds, where $y=z=(x_1)$ and $b(r)=r^2=a(r)\in{\cal K}$.
Thus, condition 1) of Theorem 3.2 is satisfied. Computing by formula $(2.4)$ the derivative $f'(t,\varphi)$ of the function $f(t,x)$ along the given system, we obtain
$$f'(t,\varphi)=2x_1(t)(-x_1(t)+x_1(t-h)\sin^2(x_2(t-h)))=$$
$$=-2x_1^2(t)+2x_1(t)x_1(t-h)\sin^2(x_2(t-h)).$$
Let us now show that $f'(t,\varphi)\leqslant 0$ for all $(t,\varphi)\in\mathbb{R}^+\times \Omega_{\,t}(f,\mu)$, where $\mu(r)=r$ for all $r\in\mathbb{R}^+$. Indeed, since $f(t,x)=x_1^2$, for any $\varphi=(\varphi_1,\varphi_2)\in \Omega_{\,t}(f)$ and $t\in\mathbb{R}^+$ the inequality
$\varphi_1^2(\vartheta)\leqslant\varphi_1^2(0)$, $-h\leqslant\vartheta\leqslant 0$, holds and, in particular, the inequality $\varphi_1^2(-h)\leqslant\varphi_1^2(0)$ is valid. From this inequality we obtain the inequality $x_1^2(t-h)\leqslant x_1^2(t)$, since $\varphi_1(-h)=x_1(t-h)$ and $\varphi_1(0)=x_1(t)$. From the last inequality we have the inequality $|x_1(t-h)|\leqslant |x_1(t)|$. From this inequality it follows that $f'(t,\varphi)\leqslant 0$. Indeed, we have
$$f'(t,\varphi)=-2x_1^2(t)+2x_1(t)x_1(t-h)\sin^2(x_2(t-h))\leqslant$$
$$\leqslant -2x_1^2(t)+|2x_1(t)x_1(t-h)\sin^2(x_2(t-h))|\leqslant -2x_1^2(t)+2|x_1(t)|\cdot |x_1(t-h)|\leqslant $$
$$\leqslant -2x_1^2(t)+2|x_1(t)|\cdot |x_1(t)|=-2x_1^2(t)+2x_1^2(t)=0.$$
Thus, it is shown that condition 2) of Theorem 3.2 is satisfied. Summing up what has been said above, we obtain that for the given system all conditions of Theorem 3.2 are satisfied and, consequently, the solutions of this system are uniformly $(x_1)$-bounded with $\varphi^{(1)}_0$-control.~~~$\blacktriangledown$

\vspace{2cm}

\noindent K.S. Lapin - Mordovian State Pedagogical University named after M.E. Evseviev,
Saransk, Russia, e-mail: klapin@mail.ru
\vspace{0.5cm}

\noindent S.V. Lapin - Serov Str., Saransk, Russia,
e-mail: slapin@mail.ru

\end{document}